\documentclass[
11pt,           
a4paper,         
leqno
]{artMP}

\RequirePackage[T1]{fontenc}                                                
\RequirePackage[utf8]{inputenc}                                           

\begin{document}

\title[{Resolvent maximal operators and Hardy spaces on Euclidean spaces}]{Resolvent maximal operators and Hardy spaces \\ on Euclidean spaces}

\author[M. Dymowski \and M. Preisner \and A. Sikora]{Micha\l \ Dymowski \and Marcin Preisner \and Adam Sikora}

\address{Michał Dymowski, Instytut Matematyczny, Uniwersytet Wroc\l awski, \ pl. Grunwaldzki 2, 50-384 Wroc\l aw, Poland }
\email{michal.dymowski@uwr.edu.pl}

\address{Marcin Preisner, Instytut Matematyczny, Uniwersytet Wroc\l awski, \ pl. Grunwaldzki 2, 50-384 Wroc\l aw, Poland }
\email{marcin.preisner@uwr.edu.pl}

\address{
	Adam Sikora, Department of Mathematics, Macquarie University, NSW 2109, Australia}
\email[Corresponding author]{adam.sikora@mq.edu.au}


\begin{abstract}
We study maximal operators \(\mathcal M_m f(x)=\sup_{t>0}|m(-t\Delta)f(x)|\)
associated with spectral multipliers of the Euclidean Laplacian. We give sufficient
conditions on \(m\) under which \(\|\mathcal M_m f\|_{L^1(\mathbb R^d)}\) is equivalent
to the classical Hardy space norm \(\|f\|_{H^1(\mathbb R^d)}\), allowing integral
kernels that are singular at the origin or have only polynomial decay at infinity.

Our principal example is the resolvent family \((I-t\Delta)^{-1}\), for which we prove
\[
\left\|\sup_{t>0}\Bigl|(I-t\Delta)^{-1}f\Bigr|\right\|_{L^1(\mathbb R^d)}
\simeq
\|f\|_{H^1(\mathbb R^d)}.
\]
The integral kernel of the resolvent is singular at the origin for \(d\geq2\).
Our assumptions also hold for semigroups generated by fractional powers of the
Laplacian and for fractional resolvents.
\end{abstract}

\maketitle

\section{Introduction}
The classical real-variable Hardy space $H^1(\Rd)$ plays an important role in harmonic analysis related to the Euclidean
Laplacian $\Delta$,
    \[
        \Delta f = \sum_{k=1}^d \frac{\partial^2f}{\partial x_k^2}.
    \]
The origins of Hardy spaces go back to the study of boundary properties of holomorphic functions in the works of Hardy and F. Riesz. The real-variable theory on $\Rd$, which is relevant here, was developed systematically from the 1960s onward, with fundamental contributions by Fefferman and Stein and others; see, for example, \cite{Fefferman_Stein, Stein_Weiss, Burkholder_Gundy_Silverstein}. A comprehensive account of the classical theory can be found in the book \cite{Stein}. Subsequently, many authors studied Hardy spaces associated with various self-adjoint operators, as well as Hardy spaces on more general underlying spaces; see, for example, \cite{CoifmanWeiss_BullAMS, Coifman-Weiss_Analyse, Macias_Segovia_Advances_Lipschitz, Uchiyama, Hofmann_Memoirs, Duong_Yan_2005, Auscher_unpublished}.

In this note, we consider the classical Hardy space $H^1(\Rd)$ on Euclidean space. Let us first recall one of the maximal-function characterizations of $H^1(\Rd)$. Let $\psi\in\ss(\Rd)$ satisfy $\int_{\Rd}\psi(x)\,dx=1$ and, for $t>0$, set  $\psi_t(x)=t^{-d/2}\psi(x/\sqrt t)$. Define
    \begin{equation}
    \label{max_psi}
        M_\psi f(x) = \sup_{t>0} \abs{(\psi_t \ast f)(x)}.
    \end{equation}
Then $H^1(\Rd)$ consists of all $f\in\ss'(\Rd)$ such that $M_\psi f\in L^1(\Rd)$ and $H^1(\Rd)$ is a Banach space with the norm
    \begin{equation}
    \label{classical}
        \norm{f}_{H^1(\Rd)} := \norm{M_\psi f}_{L^1(\Rd)}.
    \end{equation}
Moreover, $H^1(\Rd)$ is continuously embedded in $L^1(\Rd)$. Different choices of $\psi\in\ss(\Rd)$ satisfying $\int_{\Rd}\psi=1$ yield the same space and equivalent norms. An important example is provided by the Gauss--Weierstrass semigroup. Indeed, choosing the function
    \[
        \psi_{GW}(x) = (4\pi)^{-d/2} \exp(-|x|^2/4),\quad x\in \Rd,
    \]
leads to the integral kernel of $e^{t\Delta}$. The Schwartz-class assumption can also be relaxed. In particular, consider the Poisson semigroup $e^{-t\sqrt{-\Delta}}$, which is related to
    \[
        \psi_{\mathrm{P}}(x) = \frac{\Gamma((d+1)/2)}{\pi^{(d+1)/2}} \frac{1}{(1+|x|^2)^{(d+1)/2}}, \quad x\in \Rd.
    \]
Although $\psi_{\mathrm{P}}$ does not belong to the Schwartz class, the corresponding maximal function also characterizes $H^1(\Rd)$; more precisely,
    \[
        \norm{M_{\psi_{\mathrm P}}f}_{L^1(\Rd)} \simeq \norm{f}_{H^1(\Rd)}.
    \]
For these results and other classical characterizations of $H^1(\Rd)$, we refer the reader to \cite[Chapter~III]{Stein}. In fact, the maximal-function characterization of $H^1(\Rd)$ can be extended to a much larger class of kernels, see \cite{Uchiyama_book} and Theorem \ref{hardy_characterization} below.

In this note we study maximal operators associated with spectral multipliers of the Euclidean Laplacian. Consider a bounded measurable function $m:[0,\infty) \to \CC$ and the maximal operator
    \begin{equation}
    \label{max_operator}
        \mm_m f(x) = \sup_{t>0} \abs{m(-t\Delta) f(x)}.
    \end{equation}
For some multipliers $m$, the classical maximal-function characterizations of $H^1(\Rd)$ imply that
    \begin{equation}
    \label{comp2}
        \|\mm_m f\|_{L^1(\Rd)} \simeq \|f\|_{H^1(\Rd)},
    \end{equation}
where the implicit constants may depend on \(m\) and \(d\), but not on \(f\). For example, the multiplier $m_{\mathrm{GW}}(\la) = e^{-\la}$ corresponds to the Gauss--Weierstrass kernel $\psi_{GW}$, whereas $m_{\mathrm{P}}(\la) = e^{-\sqrt{\la}}$ corresponds to $\psi_{\mathrm{P}}$. More generally, suppose that \(\xi \longmapsto m(|\xi|^2) \) belongs to \(\ss(\Rd)\) and that \(m(0)=1\). Then the convolution kernel
    \begin{equation}
    \label{multiplier-kernel}
        \psi(x)=\mathcal F^{-1}\bigl(m(|\cdot|^2)\bigr)(x)
    \end{equation}
belongs to \(\ss(\Rd)\) and, under a proper Fourier-transform normalization, satisfies \( \int_{\Rd}\psi(x)\,dx=1.\) Moreover,
    \[
        m(-t\Delta)f(x)=(\psi_t*f)(x), \quad x\in \Rd.
    \]
Consequently, the classical maximal-function characterization of \(H^1(\Rd)\) gives \eqref{comp2}.

The aim of this note is to establish sufficient conditions on $m$ that allow the norm equivalence \eqref{comp2} to hold for less regular kernels. The assumptions that we impose on $m$ do not guarantee that the kernel is of Schwartz class, nor do they satisfy the assumptions of Theorem \ref{hardy_characterization} below. On the contrary, the kernels related to $m$ can be e.g. singular at the origin, not necessarily differentiable or have mild decay at infinity. Our principal motivating example is the maximal operator associated with the resolvent family. Set $m_{\mathrm{res}}(\la) = (1+\la)^{-1}$. Then the resolvent maximal function is given by
    \[
        \mm_{m_{\mathrm{res}}} f(x) = \sup_{t>0} \abs{(I-t\Delta)^{-1} f(x)}, \quad x\in \Rd.
    \]
As a corollary of our main results, we prove that \eqref{comp2} holds for $m_{\mathrm{res}}$; see  Corollary \ref{coro_resolvent}. Notice that, for \(d\geq2\), the convolution kernel of the resolvent operator is singular at the origin; in particular, it is not continuous at \(x=0\). In dimension \(d=1\), the resolvent kernel is continuous at the origin; however, it is not differentiable there. This example is discussed in more detail in Section \ref{ssec41}. Another  family of examples is given by semigroups with multipliers $m(\lambda) = e^{-\lambda^\kappa}$ for $\kappa \in (0,\infty)$, which includes subordinated semigroups when $\kappa \in (0,1)$; see Section~\ref{ssec42}. The main contribution is the reverse inequality in
Theorem~\ref{thm12}. The proof uses moment
cancellation in an average of dilates of $m$ to produce
a kernel satisfying certain regularity conditions, see Theorem \ref{hardy_characterization}.

Before stating our main results, we introduce the class of multiplier functions used throughout the paper.

\defn{def_m}
{
    Let $N\in \NN$. We say that a real-valued function
    $m\in C^N((0,\8))$ belongs to the class $\aa(N)$ if there exist
    $\varepsilon>0$ and $C>0$ with the following properties:
        \begin{enumerate}[label=(\alph*)]
            \item For $0<\lambda\leq1$,
                \begin{align*}
                    |m(\lambda)-1|
                    &\leq C\lambda^{\varepsilon},\\
                    |m^{(j)}(\lambda)|
                    &\leq C\lambda^{-j+\varepsilon},
                    \qquad j=1,\ldots,N.
                \end{align*}

            \item  There exist $p\in \NN$, $c_1,...,c_p \in \RR$,
                $
                    b_1,\ldots,b_p\in(-N,0),
                $
                and a finite linear combination of powers
                \[
                    P(\lambda)=\sum_{i=1}^p c_i\lambda^{b_i}
                \]
                such that for $\lambda\geq1$ we have
                \begin{align*}
                    |m(\lambda)-P(\lambda)|
                    &\leq C\lambda^{-N},\\
                    |m^{(j)}(\lambda)|
                    &\leq C\lambda^{-j-\varepsilon},
                    \qquad j=1,\ldots,N.
                \end{align*}
        \end{enumerate}
}

Condition~(a) is a standard Mikhlin-type condition; no asymptotic expansion is required there. At infinity, only the multiplier itself is required to have a finite power expansion. As an example, one may consider $m(\la) = (1+\la^a)^{-b}$ for $a, b>0$. The main result of this note is the following theorem.

\begin{Thm}
\label{thm12}
    Suppose that $m\in\aa(d+1)$; see Definition~\ref{def_m}.
    There exists a constant $C$ such that, for every
$f\in L^1(\Rd)$ satisfying $\mm_m f\in L^1(\Rd)$,
one has
    \[
        \norm{f}_{H^1(\Rd)}
        \leq C \norm{\mm_m f}_{L^1(\Rd)}.
    \]
\end{Thm}

The reverse inequality can be derived from the results of \cite{Christ_Grafakos_Honzik_Seeger} under slightly weaker assumptions.

\begin{Thm}
\label{thm13}
    Suppose that $m\in C^{d+1}((0,\infty))$ and that there exists $\varepsilon>0$ such that for $0<\lambda\leq 1$ 
        \begin{align*}
            |m(\lambda)-1| &\lesssim \lambda^\varepsilon, \\
            |m^{(j)}(\lambda)| &\lesssim \lambda^{-j+\varepsilon}, \qquad j=1,\ldots,d+1,
        \end{align*}
    and, for $\la\geq 1$ we have
            \begin{equation*}
            |m^{(j)}(\lambda)| \lesssim \lambda^{-j-\varepsilon}, \qquad j=0,\ldots,d+1.
            \end{equation*}
    Then the operator $\mm_m$ is bounded from $H^1(\Rd)$ to $L^1(\Rd)$; i.e. there exists a constant $C_{d,m}$ such that
    \[
        \norm{\mm_m f}_{L^1(\Rd)} \leq C_{d,m} \norm{f}_{H^1(\Rd)}.
    \]
\end{Thm}
By a standard argument $\mm_m$ is well defined on $L^1(\Rd)$. Indeed, the assumptions of Theorem~\ref{thm13} imply that
$\ff^{-1}[m(|\cdot|^2)]\in L^1(\Rd)$;
hence the operators $m(-t\Delta)$ extend
to a uniformly bounded family acting on $L^1(\Rd)$. Every $m\in\aa(d+1)$ satisfies the assumptions of Theorem~\ref{thm13}. Therefore we have the following corollary.
\begin{Cor}
\label{cor_main_equivalence}
    Let \(m\in\aa(d+1)\). Then
        \[
            \norm{\mm_m f}_{L^1(\Rd)} \simeq \norm{f}_{H^1(\Rd)}
        \]
    for every \(f\in L^1(\Rd)\).
\end{Cor}

\paragraph{\bf Organization of the paper.} In Section~\ref{sec2}, we collect the necessary tools and preliminary results. The proof of Theorem~\ref{thm12} is given in Subsection~\ref{ssec31}, while Theorem~\ref{thm13} is proved at the end of Subsection~\ref{ssec32}. In Section~\ref{sec4}, we discuss several examples, including the resolvent maximal operator.

\section{Auxiliary results}
\label{sec2}

We begin with the following elementary lemma. Although the proof is standard, we include it for completeness.

\lem{lemma_eta}
{
    Assume that $T$ is a finite subset of $\mathbb{R}$ such that $0\notin T$. Then there exists $\eta \in C^\infty_c(1,2)$ such that
        \begin{equation}\label{moments}
            \int_0^\infty \eta(\lambda)\,d\lambda=1, \qquad \text{and} \qquad
            \int_0^\infty \eta(\lambda)\lambda^\tau\,d\lambda=0,
            \qquad \text {for } \tau\in T.
        \end{equation}
}

\begin{proof}
Write $T=\{\tau_1,\ldots,\tau_N\}$, where $\tau_1,...,\tau_N$ are pairwise distinct, and put $\tau_0=0$. Choose $N+1$ distinct points $\lambda_0,...,\lambda_N\in(1,2).$ The matrix
    \( A=\big(\lambda_k^{\tau_j}\big)_{j,k=0}^N \)
is nonsingular as a~generalized Vandermonde matrix; see, for instance, Pinkus \cite[Section 4.2]{Pinkus}.

Now choose non-negative functions $\phi_0,\ldots,\phi_N\in C^\infty_c(1,2)$ with pairwise disjoint supports, with $\operatorname{supp}\phi_k$ contained in a sufficiently small neighborhood of $\lambda_k$, and normalized so that $\int \phi_k(\lambda)\,d\lambda=1.$ If the supports are sufficiently small, then the matrix
    \[
        B=\left(\int_0^\infty \phi_k(\lambda)\lambda^{\tau_j}\,d\lambda\right)_{j,k=0}^N
    \]
is arbitrarily close to $A$. Therefore $B$ is also invertible.

Let $e_0 = (1,0,...,0) \in \RR^{N+1}$ and $c = (c_0,\ldots,c_N)$ be the unique solution of $Bc = e_0$.
Set
    \[
        \eta(\lambda)=\sum_{k=0}^N c_k\phi_k(\lambda).
    \]
Then $\eta\in C^\infty_c(1,2)$, and, by construction, satisfies the moment conditions \eqref{moments}.
\end{proof}

The following lemma takes ideas from \cite[p. 99]{Stein} and produces a new function $\Psi$ that has better behavior than the original multiplier function $m$.

\lem{lem}
{
    Let $N\in\NN$ and $m\in\aa(N)$. Let $\varepsilon>0$ be as in Definition~\ref{def_m}. Then there exists $\eta\in C_c^\infty(1,2)$ such that the function
    \begin{equation}\label{def_Psi}
    \Psi(\lambda)=\int_1^2\eta(s)m(\lambda s)\,ds,
        \qquad \lambda>0,
    \end{equation}
    satisfies $\Psi \in C^N((0,\8))$ and
    \begin{align}
        |\Psi(\lambda)-1|&\lesssim \lambda^{\varepsilon},
        &&0<\lambda\leq1 ,\label{Psi_zero0}\\
        |\Psi^{(j)}(\lambda)|&\lesssim \lambda^{-j+\varepsilon},
        &&0<\lambda\leq 1,\quad j=1,\ldots,N,\label{Psi_zeroj}\\
        |\Psi^{(j)}(\lambda)|&\lesssim \lambda^{-N-j},
        &&\lambda\geq1,\quad j=0,\ldots,N.\label{Psi_inftyj}
    \end{align}
}

\begin{proof}
Let
\(
    P(\lambda)=\sum_{i=1}^p c_i\lambda^{b_i}
\)
be the power sum from Definition~\ref{def_m}. Set
\(
    T=\{b_1,\ldots,b_p\}
\) and let $\eta$ be as in Lemma~\ref{lemma_eta},
so that $\int_1^2\eta(s)\,ds=1$ and
\begin{equation}
    \label{skracania}
    \int_1^2\eta(s)s^{b_i}\,ds=0,
    \qquad i=1,\ldots,p.
\end{equation}
For $\lambda >0$ and $j=0,1,...,N$, we have
\[
    \Psi^{(j)}(\lambda)
    =\int_1^2\eta(s)s^j m^{(j)}(\lambda s)\,ds.
\]
For $\lambda\leq 1$ the estimates \eqref{Psi_zero0} and \eqref{Psi_zeroj} follow from $\int_1^2\eta(s)\,ds=1$ and the analogous properties of $m$.

Consider now $\lambda\geq1$. For $j=0,\ldots,N$, put
\[
    Q_j(s)=\frac{d^j}{ds^j}\bigl(s^j\eta(s)\bigr).
\]
By \eqref{skracania} and integration by parts,
\[
    \int_1^2  Q_j(s) P(\lambda s)\,ds
    =\sum_{i=1}^p (-1)^j c_i\lambda^{b_i} b_i(b_i-1)\cdots(b_i-j+1)
      \int_1^2\eta(s)s^{b_i}\,ds=0.
\]
Then
\begin{equation}\label{Psi_ibp_infty}
    \begin{split}
        \abs{\Psi^{(j)}(\lambda)}
        &=\abs{(-1)^j\lambda^{-j}\int_1^2 Q_j(s) m(\lambda s)\,ds}\\
        &=\abs{(-1)^j\lambda^{-j}\int_1^2 Q_j(s) (m(\lambda s)-P(\lambda s))\,ds}\\
        &\lesssim \la^{-N-j},
    \end{split} 
\end{equation}
which proves \eqref{Psi_inftyj}.
\end{proof}

The next lemma converts these one-dimensional estimates into the size and regularity of the associated convolution kernel.

\lem{finite_order_Hardy_kernel}
{
    Let $\Psi\in C^{d+1}((0,\infty))$ satisfy
    \eqref{Psi_zero0}--\eqref{Psi_inftyj} with $N=d+1$ and $\varepsilon\in(0,1/2)$.
    Set
    \begin{equation}
        \label{def_F_K}
        K(x)=\ff^{-1}\Psi(|\cdot|^2)(x).
    \end{equation}
    Then $K\in C^1(\mathbb{R}^d)$, $\int_{\mathbb{R}^d}K(x)\,dx=1$, and there exists $C>0$ such that for $\delta = 2\epsilon$ we have
    \begin{equation}\label{kernel_Uchiyama_bounds}
        |K(x)|+|\nabla K(x)|
        \leq C(1+|x|)^{-d-\delta},
        \qquad x\in\mathbb{R}^d.
    \end{equation}
}

\begin{proof}
Put $N=d+1$. For $\widehat{K}(\xi)=\Psi(|\xi|^2)$, the chain rule and
\eqref{Psi_zero0}--\eqref{Psi_inftyj} imply
\begin{align}
    |\widehat{K}(\xi)-1|&\lesssim |\xi|^{2\varepsilon},  &&0<|\xi|\leq 1,
    \label{F_zero0}\\
    |\partial^\alpha \widehat{K}(\xi)|&\lesssim |\xi|^{2\varepsilon-|\alpha|},
     &&0<|\xi|\leq 1, \ \  1\leq|\alpha|\leq N,\label{F_zeroalpha}\\
    \label{F_inftyalpha}
    |\partial^\alpha \widehat{K}(\xi)|&\lesssim |\xi|^{-2d-2-|\alpha|},
     &&|\xi|\geq 1, \ \  |\alpha|\leq N.
\end{align}
Indeed, for $1\leq|\alpha|\leq N$, every derivative of $\widehat{K}$ is a finite sum of terms
$Q_{\alpha,q}(\xi)\Psi^{(q)}(|\xi|^2)$, where
$Q_{\alpha,q}$ is homogeneous of degree $2q-|\alpha|$.

Choose $\chi\in C_c^\infty(B(0,2))$ with $\chi\equiv1$ on $B(0,1)$, and set
\[
    F=\widehat K-\chi,
    \qquad H=\ff^{-1}F=K-\ff^{-1}\chi.
\]
Since $\ff^{-1}\chi$ is a Schwartz function, it suffices to show that $H\in C^1$
and satisfies the bound in \eqref{kernel_Uchiyama_bounds} with $H$ in place of $K$.
To this end, let $\varphi\in C_c^\infty(\mathbb{R}^d\setminus\{0\})$ be supported in $\{1/2<|\xi|<2\}$ and satisfy
\[
    \sum_{k\in\mathbb Z}\varphi(2^{-k}\xi)=1,
    \qquad \xi\neq0.
\]
Set
\[
    F_k(\xi)=F(\xi)\varphi(2^{-k}\xi),
    \qquad    \widetilde F_k(\xi)=F_k(2^k\xi)=F(2^k\xi)\varphi(\xi).
\]
    The estimates \eqref{F_zero0}--\eqref{F_inftyalpha}, together with the definition of $F$, give
\begin{equation}\label{Bk_bounds}
    \max_{|\alpha|\leq N}\|\partial^\alpha \widetilde{F}_k\|_\infty
    \lesssim A_k,
    \qquad
    A_k=
    \begin{cases}
        2^{2\varepsilon k},&k\leq0,\\
        2^{-2(d+1)k},&k\geq1.
    \end{cases}
\end{equation}
All $\widetilde{F}_k$ are supported in the same annulus. Denote 
\[
    H_k(x)=\ff^{-1}F_k(x)=2^{kd}(\ff^{-1}\widetilde F_k)(2^kx).
\]
Fourier inversion, followed by $N=d+1$ integrations by parts, therefore gives
\begin{equation}\label{Hk_size}
    \begin{split}
        |H_k(x)|
    &\lesssim A_k2^{kd}(1+2^k|x|)^{-d-1},\\
    |\nabla H_k(x)|
    &\lesssim A_k2^{k(d+1)}(1+2^k|x|)^{-d-1}.
    \end{split}
\end{equation}
\smallskip
\noindent\textit{Case 1: $|x|\leq1$.}
From \eqref{Hk_size}, we obtain
\[
    \sum_{k\in\mathbb Z}\bigl(|H_k(x)|+|\nabla H_k(x)|\bigr)
    \lesssim
    \sum_{k\leq0}2^{k(d+2\varepsilon)}
    +\sum_{k\geq1}2^{-k(d+1)}
    \leq C.
\]

\smallskip
\noindent\textit{Case 2: $|x|>1$.}
Let $k_0=-[\log_2|x|]-1$ so that $2^{k_0}\simeq |x|^{-1}$.
By \eqref{Bk_bounds} and \eqref{Hk_size},
\begin{align*}
    \sum_{k\in\mathbb Z}\bigl(|H_k(x)|+|\nabla H_k(x)|\bigr)
    &=\sum_{k=-\infty}^{k_0}... +\sum_{k=k_0+1}^0... +\sum_{k=1}^{\infty}...\\
    &\lesssim \sum_{k\leq k_0}2^{k(d+2\varepsilon)}
    +|x|^{-d-1}\sum_{k=k_0+1}^0 2^{k(2\varepsilon-1)}
    +|x|^{-d-1}\sum_{k\geq1}2^{-2k(d+1)}\\
    &\lesssim 2^{k_0(d+2\varepsilon)}
    +|x|^{-d-1}2^{k_0(2\varepsilon-1)}+|x|^{-d-1}\\
    &\lesssim |x|^{-d-\delta}.
\end{align*}
Summarizing the two cases, we obtain, for all $x\in\mathbb R^d$,
\[
    \sum_{k\in\mathbb Z}\bigl(|H_k(x)|+|\nabla H_k(x)|\bigr)
    \lesssim(1+|x|)^{-d-\delta}.
\]
The summable majorants in Case~1 hold for all $x$, so $\sum_k H_k$ and $\sum_k\nabla H_k$ converge uniformly.
Moreover, $\sum_k\|F_k\|_1\lesssim\sum_k A_k2^{kd}<\infty$, so $F=\sum_kF_k$ in $L^1$, hence $H=\sum_kH_k$.
Thus $\nabla H=\sum_k\nabla H_k$ by termwise differentiation.
Since $K=H+\ff^{-1}\chi$ and $\ff^{-1}\chi \in \mathcal{S}(\mathbb{R}^d)$,
we conclude that $K\in C^1$ and \eqref{kernel_Uchiyama_bounds} holds.
Finally, from \eqref{F_zero0} we conclude that $\widehat K(0)=1$ and
\(
    \int_{\mathbb R^d}K(x)\,dx=\widehat K(0)=1.
\)

\end{proof}

The following radial maximal-function characterization is a consequence of Uchiyama's theorem; see \cite[Remark~9.2]{Uchiyama_book}. We state the version used in the proof of Theorem~\ref{thm12}.

\thm{hardy_characterization}{
    Let $\psi\in C^1(\mathbb{R}^d)$ and suppose that
    \(
        \int_{\mathbb{R}^d}\psi(x)\,dx=1.
    \)
    Assume that there exist $\delta, C>0$ such that
    \begin{equation}\label{Uchiyama_kernel_condition}
        |\psi(x)|+|\nabla\psi(x)|
        \leq C(1+|x|)^{-d-\delta},
        \qquad x\in\mathbb{R}^d.
    \end{equation}
    Then, for $f\in L^1(\mathbb{R}^d)$ we have
    \[
        \|M_\psi f\|_{L^1(\mathbb{R}^d)}
        \simeq
        \|f\|_{H^1(\mathbb{R}^d)}.
    \]
}

\begin{proof}
Choose $0<a<\min(1,\delta)$ and $\tau=\delta-a$. We claim that $\psi\in\Lambda_a$ and
    \begin{equation}
        \label{Uchiyama_norm_condition}
        \|\psi\|_{B,a,\tau}<\infty
    \end{equation}
with the notation of \cite[Definition~3.4]{Uchiyama_book}. Then the proof is finished, see \cite[Remark~9.2]{Uchiyama_book}.

Now we prove \eqref{Uchiyama_norm_condition}. Clearly, $|\psi(x)-\psi(y)|\leq C\min(1,|x-y|)\leq C|x-y|^a$, so $\psi \in \Lambda_a$. Choose nonnegative smooth functions $\eta_0$, $\eta$ such that $\supp \, \eta_0 \subseteq B(0,1/2)$, $\supp \, \eta \subseteq B(0,1/2)\setminus B(0,1/8)$, and $\eta_0(x) + \sum_{k=1}^\8 \eta(2^{-k}x) =1$.
Consider first $g(x)=\eta_0(x) \psi(x)$. Similarly as before, we have
$$
|g(x)-g(y)|\leq C \min(1,|x-y|) \leq C |x-y|^a.
$$
Denote $g_k(x) = \eta(x) \psi(2^{k} x)$, so that $|2^{k} x|\sim 2^{k}$ on $\supp\, g_k$. 
By \eqref{Uchiyama_kernel_condition},
\begin{align*}
    |g_k(x)-g_k(y)| &\leq C 2^{-k(d+\delta)},\\
    |g_k(x)-g_k(y)| &\leq C|x-y| 2^{-k(d+\delta -1)}.
\end{align*}
Combining the last two estimates yields
    $$
    |g_k(x)-g_k(y)| \leq C \left(|x-y|2^{-k(d+\delta -1)}\right)^a \left(2^{-k(d+\delta)}\right)^{1-a} = C 2^{-k(d+\tau)} |x-y|^a.
    $$
The proof of \eqref{Uchiyama_norm_condition} is complete.
\end{proof}

\section{Proofs}

\subsection{Proof of Theorem \ref{thm12}.}
\label{ssec31}

\begin{proof}
Assume that $m\in\aa(d+1)$ and $\mm_m f\in L^1(\Rd)$. Without loss of generality we may assume that $\varepsilon \in(0,1/2)$. By Lemma~\ref{lem}, there exists $\eta\in C_c^\infty(1,2)$ such that the function $\Psi$ defined by \eqref{def_Psi} satisfies \eqref{Psi_zero0}--\eqref{Psi_inftyj}. Moreover,
\[
    \Psi(-t\Delta)f
    =\int_1^2\eta(s)m(-st\Delta)f\,ds,
\]
and hence
\begin{equation}\label{eq31}
    \mm_\Psi f(x)
    \leq \int_1^2|\eta(s)|\sup_{r>0}|m(-r\Delta)f(x)|\,ds
    \lesssim \mm_m f(x).
\end{equation}

Set
\[
    F(\xi)=\Psi(|\xi|^2),\qquad K=\ff^{-1}F.
\]
By Lemma~\ref{finite_order_Hardy_kernel} there exists $\delta>0$ such that
\[
    K\in C^1(\mathbb{R}^d),\qquad
    |K(x)|+|\nabla K(x)|\lesssim(1+|x|)^{-d-\delta},
    \qquad
    \int_{\mathbb{R}^d}K=1.
\]
Thus Theorem~\ref{hardy_characterization} applies to $K$. Since $\Psi(-t\Delta)$ is convolution with $t^{-d/2}K(\cdot/\sqrt t)$, we have $\mm_\Psi=M_K$, and therefore
\[
    \|f\|_{H^1(\Rd)}
    \lesssim \|M_Kf\|_{L^1(\Rd)}
    =\|\mm_\Psi f\|_{L^1(\Rd)}
    \lesssim \|\mm_mf\|_{L^1(\Rd)}.
\]
\end{proof}

\subsection{Proof of Theorem \ref{thm13}}
\label{ssec32}

In this subsection we prove the inequality
    \[
        \norm{\mm_m f}_{L^1(\Rd)} \lesssim \norm{f}_{H^1(\Rd)},
    \]
where $\mm_m$ is defined by \eqref{max_operator}.
The following result is a special radial version of \cite[Theorem 1.2(iii)]{Christ_Grafakos_Honzik_Seeger}.

\begin{Thm}
\label{thm_CGHS}
    Let \(\phi\in C_c^\infty(0,\infty)\) satisfy \(0\leq\phi\leq1\), \(\phi=1\) on \([2^{-1/2},2^{1/2}]\), and \(\operatorname{supp}\phi\subseteq[2^{-1},2]\). Suppose that for $\wt{m}\in L^\infty (0,\8)$ there exist \(\delta>0\) and a sequence \(\omega:\mathbb Z\to[0,\infty)\) such that
        \begin{equation}\label{ass_Honzik}
            \sup_{x\in \Rd} \eee{1+|x|}^{d+\delta} \abs{\ff^{-1} \eee{\phi(|\cdot|) \wt{m}(2^k |\cdot|)}(x)} \leq \omega(k), \quad k\in \ZZ.
        \end{equation}
   Let \(\omega^*:\mathbb{N}_0\to[0,\infty)\) denote the non-increasing rearrangement of the sequence \(\{\omega(k)\}_{k\in\mathbb{Z}}\).
    Assume that
    \[
        \omega^*(0)+\sum_{j=1}^\8 \frac{\omega^*(j)}{j} < \8.
    \]
    Then the maximal operator
        \[
            \wt{\mm}_{\wt{m}} f(x) =  \sup_{t>0} \left| \ff^{-1}\left[ \widetilde m(t|\cdot|)\widehat f(\cdot) \right] (x) \right|
        \]
    is bounded from $H^1(\Rd)$ to $L^1(\Rd)$.
\end{Thm}

Given \(m\in L^\8[0,\8)\), define
    \[
        \widetilde m(\lambda)=m(\lambda^2), \qquad \lambda>0.
    \]
Since
    \( m(t|\xi|^2)=\widetilde m(\sqrt t\,|\xi|), \)
a change of parameter gives
    \begin{equation}\label{change_par}
        \mm_m f(x) = \sup_{t>0} \left| \ff^{-1}\left[ \widetilde m(t|\cdot|)\widehat f(\cdot) \right] (x) \right| = \widetilde{\mm}_{\wt m}f(x).
    \end{equation}

The following proposition is a direct consequence of Theorem \ref{thm_CGHS}.

\begin{Prop}
\label{thm13prop}
    Let $m\in C^{d+1}((0,\infty))$. Suppose that, for some $\varepsilon>0$,
        \begin{align}
            |m^{(j)}(\lambda)| &\lesssim \lambda^{-j+\varepsilon}, &&0<\lambda\leq1,\quad j=0,\ldots,d+1, \label{eq222}\\
            |m^{(j)}(\lambda)| &\lesssim \lambda^{-j-\varepsilon}, &&\lambda\geq1,\quad j=0,\ldots,d+1. \label{eq111}
        \end{align}
    Then $\mm_m$ is bounded from $H^1(\mathbb{R}^d)$ to $L^1(\mathbb{R}^d)$, that is, there exists $C>0$, independent of $f$, such that
        \[
            \norm{\mm_m f}_{L^1(\Rd)} \leq C \norm{f}_{H^1(\Rd)}.
        \]
\end{Prop}

\begin{proof}
    The assumptions with $j=0$ imply that $m\in L^\infty((0,\infty))$.
    Set $\widetilde m(\lambda)=m(\lambda^2)$, $\lambda>0$, and let $\phi$ be as in Theorem~\ref{thm_CGHS}.
    For $k\in\mathbb{Z}$, define
    \[
        a_k(\xi)=\phi(|\xi|)\widetilde m(2^k|\xi|)
        =\phi(|\xi|)m(4^k|\xi|^2), \qquad \xi\in\mathbb{R}^d.
    \]
    All these functions are supported in the fixed annulus
    $\{\xi\in\mathbb{R}^d:2^{-1}\leq|\xi|\leq2\}$.
    We claim that
    \begin{equation}\label{ak_derivative_estimate}
        \max_{|\alpha|\leq d+1}
        \|\partial^\alpha a_k\|_{L^\infty(\mathbb{R}^d)}
        \lesssim 4^{-\varepsilon|k|}.
    \end{equation}
    Indeed, the product and chain rules express $\partial^\alpha a_k$ as a finite sum of terms
    \[
        4^{kq}c_{\alpha,q}(\xi)m^{(q)}(4^k|\xi|^2),
        \qquad 0\leq q\leq|\alpha|,
    \]
    where the coefficients $c_{\alpha,q}$ are smooth, supported in the fixed annulus, and independent of $k$.
    For $k\geq1$ and $0\leq q\leq d+1$, \eqref{eq111} yields
    \[
        4^{kq}|m^{(q)}(4^k|\xi|^2)|
        \lesssim 4^{-\varepsilon k},
    \]
    For $k\leq-1$, \eqref{eq222} gives, for every $0\leq q\leq d+1$,
    \[
        4^{kq}|m^{(q)}(4^k|\xi|^2)|
        \lesssim 4^{\varepsilon k}=4^{-\varepsilon|k|}.
    \]
    The case $k=0$ follows from the boundedness of the derivatives of $m$ on $[1/4,4]$. This proves \eqref{ak_derivative_estimate}.
    
    Let $K_k=\ff^{-1}a_k$. Since all $a_k$ are supported in the same fixed annulus, Fourier inversion and integration by parts $d+1$ times yield
    \begin{equation}\label{ak_kernel_interpolated}
        |K_k(x)|\lesssim
        4^{-\varepsilon|k|}(1+|x|)^{-d-1}.
    \end{equation}
    Thus \eqref{ass_Honzik} holds with $\delta=1$ and
    $\omega(k)=C4^{-\varepsilon|k|}$.
    Since $\omega\in\ell^1(\mathbb{Z})$, its non-increasing rearrangement satisfies the assumption of Theorem~\ref{thm_CGHS}. The conclusion follows from Theorem~\ref{thm_CGHS} and \eqref{change_par}.
\end{proof}

We now turn to the proof of Theorem \ref{thm13}. The main difference between Theorem \ref{thm13} and Proposition~\ref{thm13prop} concerns the behavior of the multiplier at the origin. In Theorem \ref{thm13}, we have $m(0^+)=1$, whereas the assumptions of Proposition \ref{thm13prop} imply $m(0^+)=0$.

\begin{proof}[Conclusion of the proof of Theorem \ref{thm13}]
    Set
        \[
            m(\la) = m_1(\la)+m_2(\la),
        \]
    where $m_1\in C_c^\infty(\mathbb{R})$ is chosen so that $m_1(\la)=1$ for $\la \in[0,1]$. Then $m_2$ satisfies the assumptions of Proposition \ref{thm13prop}. Similarly as in the proof of Theorem \ref{thm12}, the operator $m_1(-t\Delta)$ is a convolution operator with the kernel $t^{-d/2} \ff^{-1} \psi(x/\sqrt{t})$, where $\psi(\xi) = m_1(|\xi|^2)$, $\xi \in \Rd$. Obviously, $\ff^{-1} \psi \in \ss(\Rd)$ and $\int_\Rd \ff^{-1} \psi (x) \, dx = 1.$ Thus, using \eqref{classical} and Proposition \ref{thm13prop} we get
        \[
            \norm{\mm_m f}_{L^1(\Rd)} \leq \norm{\mm_{m_1} f}_{L^1(\Rd)} + \norm{\mm_{m_2} f}_{L^1(\Rd)} \lesssim \norm{f}_{H^1(\Rd)}.
        \]
\end{proof}

\section{Applications}
\label{sec4}

\subsection{Resolvent maximal functions}
\label{ssec41}

Consider the maximal operator associated with the resolvent family,
    \[
    \mm_{m_{\mathrm{res}}} f(x) = \sup_{t>0} \abs{(I-t\Delta)^{-1} f(x)}.
    \]
Here $m_{\mathrm{res}}(\la) = (1+\la)^{-1}$. It is straightforward to verify that this function satisfies the assumptions of Corollary \ref{cor_main_equivalence}. Hence
    \begin{equation}
    \label{res_char}
    \norm{f}_{H^1(\Rd)} \simeq \norm{\mm_{m_{\mathrm{res}}}f}_{L^1(\Rd)}.
    \end{equation}
The question whether \eqref{res_char} holds was one of the main motivations of this study. Recall that
    \[
    (I-t\Delta)^{-1} f(x) = \int_\Rd R_t(x-y) f(y)\, dy, \quad x\in \Rd,
    \]
where
    \[
    R_1(x) = (2\pi)^{-d/2} |x|^{1-d/2} K_{d/2-1}\eee{|x|},
    \qquad
    R_t(x) = t^{-d/2} R_1\eee{x/\sqrt{t}}.
    \]
Here \(K_\nu\) denotes the modified Bessel function of the second kind of order \(\nu\).

The kernel $R_t$ can be written explicitly in odd dimensions. In particular,
    \begin{align*}
    R_t(x) &=\frac{1}{2\sqrt{t}} e^{-|x|/\sqrt t}, &&d=1,\\
    R_t(x) &=\frac{1}{4\pi t|x|}e^{-|x|/\sqrt t}, &&d=3.
    \end{align*}
The kernel \(R_t\) extends continuously to the origin only when \(d=1\). In even dimensions, the asymptotic expansions of the functions \(K_{d/2-1}\) at the origin may involve logarithmic terms; see, for instance, \cite{Abramowitz_Stegun}. In particular, for \(d=2\),
    \[
    R_1(x)\sim (2\pi)^{-1} \log|x|^{-1} \qquad\text{as }|x|\to 0.
    \]
Corollary \ref{cor_main_equivalence} therefore gives the following characterization.

\cor{coro_resolvent}{
Let \(d\in\mathbb{N}\). Then the classical Hardy space \(H^1(\mathbb{R}^d)\) coincides with
    \[
    H^1_{\mathrm{res}}(\mathbb{R}^d)
    :=
    \left\{
    f\in L^1(\mathbb{R}^d):
    \sup_{t>0}\left|(I-t\Delta)^{-1}f\right|\in L^1(\mathbb{R}^d)
    \right\}.
    \]
Moreover,
    \[
    \|f\|_{H^1_{\mathrm{res}}(\mathbb{R}^d)}
    :=
    \left\|\sup_{t>0}\left|(I-t\Delta)^{-1}f\right|\right\|_{L^1(\mathbb{R}^d)}
    \]
is comparable to \(\|f\|_{H^1(\mathbb{R}^d)}\).
}

\rem{rem_frac_resolvents}{
More generally, for every \(a,b>0\), the multiplier
    \[
    m_{a,b}(\lambda)=(1+\lambda^a)^{-b}
    \]
belongs to \(\aa(d+1)\). Consequently,
    \[
    \|f\|_{H^1(\mathbb{R}^d)}
    \simeq
    \left\|\sup_{s>0}\left|(I+s(-\Delta)^a)^{-b}f\right|\right\|_{L^1(\mathbb{R}^d)}.
    \]
}

\subsection{Semigroups generated by powers of the Laplacian}
\label{ssec42}

Let $\kappa>0$ and consider
    \(
    m_\kappa(\lambda)=e^{-\lambda^\kappa}.
    \)
Since
    \[
    m_\kappa(-t\Delta)=e^{-t^\kappa(-\Delta)^\kappa},
    \]
a change of parameter \(s=t^\kappa\) gives
    \[
    \mm_{m_\kappa}f(x)
    =\sup_{s>0}\abs{e^{-s(-\Delta)^\kappa}f(x)}.
    \]
For \(\kappa=1\), this is the heat semigroup, while for \(\kappa=\frac12\) it is the Poisson semigroup; see, for instance, \cite[Chapter III]{Stein}. More generally, when \(0<\kappa<1\), the semigroup \(e^{-s(-\Delta)^\kappa}\) is subordinated to the heat semigroup. Clearly, $m_\kappa\in\aa(d+1)$ for every $\kappa>0$, and Corollary \ref{cor_main_equivalence} yields the following.

\cor{coro_power_semigroups}{
For every \(\kappa>0\) and every \(f\in L^1(\mathbb{R}^d)\),
    \[
    \left\|\sup_{s>0}\left|e^{-s(-\Delta)^\kappa}f\right|\right\|_{L^1(\mathbb{R}^d)}
    \simeq
    \|f\|_{H^1(\mathbb{R}^d)}.
    \]
}

\noindent
{\bf Acknowledgements.}
We would like to thank Jacek Dziuba\'{n}ski  for  making valuable suggestions.

\noindent
{\bf Funding.}
M.P. and A.S. were  partly supported by the Australian Research Council (ARC) Discovery Grant DP200101065.

\def\cprime{$'$}
\providecommand{\bysame}{\leavevmode\hbox to3em{\hrulefill}\thinspace}
\providecommand{\MR}{\relax\ifhmode\unskip\space\fi MR }
\providecommand{\MRhref}[2]{%
  \href{http://www.ams.org/mathscinet-getitem?mr=#1}{#2}
}
\providecommand{\href}[2]{#2}


\begin{thebibliography}{10}

\bibitem{Abramowitz_Stegun}
M.~Abramowitz and I.A. Stegun, \emph{Handbook of mathematical functions with formulas, graphs, and mathematical tables}, National Bureau of Standards Applied Mathematics Series, vol.~55, For sale by the Superintendent of Documents, U.S. Government Printing Office, Washington, D.C., 1964.

\bibitem{Auscher_unpublished}
P.~Auscher, X.T. Duong, and A.~McIntosh, \emph{Boundedness of banach space valued singular integral operators and hardy spaces}, Unpublished preprint, 2005.

\bibitem{Burkholder_Gundy_Silverstein}
D.L. Burkholder, R.F. Gundy, and M.L. Silverstein, \emph{A maximal function characterization of the class {$H^{p}$}}, Trans. Amer. Math. Soc. \textbf{157} (1971), 137--153.

\bibitem{Christ_Grafakos_Honzik_Seeger}
M.~Christ, L.~Grafakos, P.~Honz\'ik, and A.~Seeger, \emph{Maximal functions associated with {F}ourier multipliers of {M}ikhlin-{H}\"ormander type}, Math. Z. \textbf{249} (2005), no.~1, 223--240.

\bibitem{Coifman-Weiss_Analyse}
R.R. Coifman and G.~Weiss, \emph{Analyse harmonique non-commutative sur certains espaces homog\`enes}, Lecture Notes in Mathematics, Vol. 242, Springer-Verlag, Berlin-New York, 1971, {\'E}tude de certaines int{\'e}grales singuli{\`e}res.

\bibitem{CoifmanWeiss_BullAMS}
\bysame, \emph{Extensions of {H}ardy spaces and their use in analysis}, Bull. Amer. Math. Soc. \textbf{83} (1977), no.~4, 569--645.

\bibitem{Duong_Yan_2005}
X.~T. Duong and L.~Yan, \emph{Duality of {H}ardy and {BMO} spaces associated with operators with heat kernel bounds}, J. Amer. Math. Soc. \textbf{18} (2005), no.~4, 943--973.

\bibitem{Fefferman_Stein}
C.~Fefferman and E.~M. Stein, \emph{{$H^{p}$} spaces of several variables}, Acta Math. \textbf{129} (1972), no.~3-4, 137--193.

\bibitem{Hofmann_Memoirs}
S.~Hofmann, G.~Lu, D.~Mitrea, M.~Mitrea, and L.~Yan, \emph{Hardy spaces associated to non-negative self-adjoint operators satisfying {D}avies-{G}affney estimates}, Mem. Amer. Math. Soc. \textbf{214} (2011), no.~1007, vi+78.

\bibitem{Macias_Segovia_Advances_Lipschitz}
R~A. Mac{\'{\i}}as and C.~Segovia, \emph{Lipschitz functions on spaces of homogeneous type}, Adv. in Math. \textbf{33} (1979), no.~3, 257--270.

\bibitem{Pinkus}
A.~Pinkus, \emph{Totally positive matrices}, Cambridge Tracts in Mathematics, vol. 181, Cambridge University Press, 2010.

\bibitem{Stein}
E.~M. Stein, \emph{Harmonic analysis: real-variable methods, orthogonality, and oscillatory integrals}, Princeton Mathematical Series, vol.~43, Princeton University Press, Princeton, NJ, 1993, With the assistance of Timothy S. Murphy, Monographs in Harmonic Analysis, III.

\bibitem{Stein_Weiss}
E.~M. Stein and G.~Weiss, \emph{On the theory of harmonic functions of several variables. {I}. {T}he theory of {$H^{p}$}-spaces}, Acta Math. \textbf{103} (1960), 25--62.

\bibitem{Uchiyama}
A.~Uchiyama, \emph{A maximal function characterization of {$H^{p}$} on the space of homogeneous type}, Trans. Amer. Math. Soc. \textbf{262} (1980), no.~2, 579--592.

\bibitem{Uchiyama_book}
Akihito Uchiyama, \emph{Hardy spaces on the {Euclidean} space}, Springer Monographs in Mathematics, Springer, Tokyo, 2001.

\end{thebibliography}
\end{document}